\documentclass[10pt,twocolumn]{article}
\usepackage[utf8]{inputenc}
\usepackage[T1]{fontenc}
\usepackage{lmodern}
\usepackage[margin=0.75in]{geometry}
\usepackage{amsmath,amssymb}
\usepackage{booktabs}
\usepackage{array}
\usepackage{graphicx}
\usepackage{cite}
\usepackage{amsthm}
\usepackage{placeins}
\usepackage{authblk}
\usepackage{xfp}
\usepackage{siunitx}
\usepackage{xcolor}
\usepackage{tikz}
\usetikzlibrary{positioning,arrows.meta,fit}
\usepackage[hidelinks]{hyperref}
\graphicspath{{figures/}}

\newtheorem{proposition}{Proposition}
\newcommand{\LB}{\mathrm{LB}}
\newcommand{\HV}{\mathrm{HV}}
\newcommand{\PM}{P_{\mathrm{M}}}
\newcommand{\pct}[1]{\num[round-mode=places,round-precision=2]{\fpeval{100*#1}}}
\definecolor{cblue}{HTML}{2A78D6}
\definecolor{corange}{HTML}{EB6834}
\definecolor{caqua}{HTML}{1BAF7A}
\definecolor{cink}{HTML}{1A1A1A}
\newcommand{\NInst}{57}
\newcommand{\baseAboveMaxMSnd}{22}
\newcommand{\baseCapMin}{15}

\newcommand{\buildupPub}{4.4}
\newcommand{\buildupSnd}{3.9}
\newcommand{\buildupSyn}{2.0}
\newcommand{\cpuLineGainEr}{0.0001}
\newcommand{\cpuLineGainRgg}{0.0038}

\newcommand{\epsMaxBi}{1.60}

\newcommand{\epsMaxScale}{0.9}

\newcommand{\epsMeanPub}{0.43}
\newcommand{\epsMeanSnd}{1.01}
\newcommand{\epsMeanSyn}{0.80}

\newcommand{\etaBoundMean}{0.9877}
\newcommand{\etaBoundMin}{0.9249}
\newcommand{\etaConvexLimit}{0.9897}

\newcommand{\etaFrontMean}{0.9982}
\newcommand{\etaFrontMin}{0.9949}
\newcommand{\famEpsAnti}{1.05}
\newcommand{\famEpsCorr}{0.57}
\newcommand{\famEpsMaxAll}{1.92}

\newcommand{\famEpsUni}{0.86}

\newcommand{\famNRuns}{135}

\newcommand{\kempeBudget}{3\cdot10^{8}}

\newcommand{\lpRggFour}{2713}

\newcommand{\lpRggThree}{884}
\newcommand{\lpToNineNinePub}{12.8}
\newcommand{\lpToNineNineSnd}{12.3}
\newcommand{\lpToNineNineSyn}{12.9}

\newcommand{\mMaxSnd}{166}
\newcommand{\mMaxSyn}{2000}

\newcommand{\mMinSnd}{15}

\newcommand{\nAtConvexLimit}{13}
\newcommand{\nAttr}{26}

\newcommand{\nBaseAboveSnd}{3}

\newcommand{\nBaseCapped}{5}
\newcommand{\nBaseFigAbove}{110}
\newcommand{\nBaseFigRuns}{114}

\newcommand{\nBaseInstSnd}{26}

\newcommand{\nBaseRunsAll}{570}

\newcommand{\nBnb}{26}
\newcommand{\nBnbFilesChecked}{26}
\newcommand{\nCalib}{26}
\newcommand{\nCertsCorpusChecked}{57}
\newcommand{\nCorpusVerified}{57}
\newcommand{\nCpsatAgree}{25}

\newcommand{\nForgeries}{35}

\newcommand{\nFrontRggFour}{3753}
\newcommand{\nFrontRggThree}{1921}
\newcommand{\nGlobalExact}{16}
\newcommand{\nGlobalOther}{10}
\newcommand{\nIdentical}{57}

\newcommand{\nKempeEmptyAll}{46}

\newcommand{\nLeavesChecked}{537\,535}

\newcommand{\nNewPtsBnb}{3252}
\newcommand{\nNewPtsKempeBnb}{2867}

\newcommand{\nPobjCertsChecked}{20\,796}
\newcommand{\nPobjFilesChecked}{28}
\newcommand{\nProvenCheckedExact}{583}

\newcommand{\nProvenPtsSndThree}{745}

\newcommand{\nPub}{16}
\newcommand{\nScaleChecked}{6}
\newcommand{\nSfNets}{5}
\newcommand{\nSnd}{26}
\newcommand{\nSndThree}{26}

\newcommand{\nStepsBnb}{8668}
\newcommand{\nSyn}{15}

\newcommand{\nTreesChecked}{8668}
\newcommand{\nVarChecked}{135}
\newcommand{\nodesBnb}{1\,066\,402}

\newcommand{\qErFiftyK}{0.9879}
\newcommand{\qErHundredK}{0.9880}
\newcommand{\qErTenK}{0.9884}
\newcommand{\qLcMeanPub}{0.9850}
\newcommand{\qLcMeanSnd}{0.9573}
\newcommand{\qLcMeanSyn}{0.9356}
\newcommand{\qMeanPub}{0.9917}
\newcommand{\qMeanSnd}{0.9859}
\newcommand{\qMeanSndThree}{0.9614}
\newcommand{\qMeanSyn}{0.9678}

\newcommand{\qMinScale}{0.956}

\newcommand{\qMinSndThree}{0.9175}

\newcommand{\qNormMeanPub}{0.9882}

\newcommand{\qNormMeanSndThree}{0.9271}
\newcommand{\qNormMeanSyn}{0.9477}

\newcommand{\qPeelsMeanPub}{0.9771}
\newcommand{\qPeelsMeanSnd}{0.9476}
\newcommand{\qPeelsMeanSyn}{0.9394}
\newcommand{\qPreKempeMeanPub}{0.9802}
\newcommand{\qPreKempeMeanSnd}{0.9737}
\newcommand{\qPreKempeMeanSyn}{0.9527}
\newcommand{\qRggFiftyK}{0.9568}
\newcommand{\qRggFour}{0.8413}
\newcommand{\qRggHundredK}{0.9562}

\newcommand{\qRggTenK}{0.9662}
\newcommand{\qRggThree}{0.9304}
\newcommand{\qStairMeanPub}{0.9788}
\newcommand{\qStairMeanSnd}{0.9740}
\newcommand{\qStairMeanSyn}{0.9585}

\newcommand{\scaleLpStartText}{Every LP level at $m\approx10^4$ starts from an interior-point solution, from the interior-point solver IPX of HiGHS with crossover. Later separation rounds solve the LP again with warm-started dual simplex.}
\newcommand{\sfAbileneLast}{0.007}
\newcommand{\sfAbileneOne}{0.159}
\newcommand{\sfCMax}{16}
\newcommand{\sfRatioMax}{0.50}
\newcommand{\sfRatioMin}{0.42}
\newcommand{\shareFront}{0.17}

\newcommand{\shareNonConvex}{0.62}

\newcommand{\shareRelax}{0.21}

\newcommand{\spearmanNonConvex}{-0.48}
\newcommand{\spearmanNonConvexP}{0.01}

\title{\bf\large Certified Pareto Fronts for Multi-Objective Edge Coloring:\\
Exact Dual Certificates, Kempe Search, and Proof-Carrying Branch and Bound}

\author[1]{Om Amol Tathed}
\author[2]{Md Abu Talhamainuddin Ansary$^{*}$}
\author[1]{Bikash Chandra Nayak}
\affil[1]{Department of Physics and Computer Science \& Engineering\protect\\
Indian Institute of Technology Jodhpur\protect\\
Jodhpur, Rajasthan, India}
\affil[2]{Department of Mathematics\protect\\
Indian Institute of Technology Jodhpur\protect\\
Jodhpur, Rajasthan, India}
\affil[ ]{$^{*}$Corresponding author: \texttt{md.abutalha2009@gmail.com}}
\date{}

\begin{document}
\twocolumn[{%
\renewcommand\twocolumn[1][]{#1}%
\maketitle
\begin{abstract}
\noindent
This paper develops a certifying framework that computes trade-off
solutions together with rigorous, independently checkable guarantees of their quality. A configuration linear program (LP) is formulated which provides dual certificates that bound the front at every trade-off level. LP rounding and Kempe-chain Pareto local search generate feasible solutions, including trade-offs missed by weighted-sum optimization. The certificates prove that every true Pareto point is approximated within a factor $1+\varepsilon$ in every objective, and give a lower bound on the
fraction of true hypervolume captured by the returned front. A decomposition of the certified gap explains why non-convex trade-offs can remain unresolved by scalarized relaxations. A proof-carrying branch and bound searches these remaining regions. An
independent checker verifies the dual certificates and branching proofs using exact
integer arithmetic, without an LP solver.

\medskip\noindent
Experiments on $\NInst$ benchmark instances yield mean certified $\varepsilon$ values of
$\epsMeanSyn\%$, $\epsMeanPub\%$, and $\epsMeanSnd\%$ for synthetic graphs, public graphs,
and SNDlib networks, respectively, with SNDlib measured before branching. Branch and bound
certifies exact fronts within the reference box on all $\nBnb$ SNDlib networks. On random
geometric and Erd\H{o}s--R\'enyi graphs with approximately $10^5$ edges, the returned fronts
provably capture at least $\pct{\qRggHundredK}\%$ and $\pct{\qErHundredK}\%$ of the true
hypervolume, respectively, at a reference point equal to $1.1$ times each front's
componentwise maximum. The framework makes the quality of approximate scheduling trade-offs
independently auditable at scale.

\end{abstract}
\section{Introduction}\label{sec:intro}
}]

In link scheduling under the node-exclusive interference model, a node can serve at most one
of its links at a time, so a conflict-free schedule is a proper edge coloring of the network
graph~\cite{hajek}. We call the colors \emph{slots} and number them
$1,2,\dots$. Serving a link $e$ of weight $w(e)$ in slot $s(e)$ costs $w(e)s(e)$, so heavy
links compete for the early slots. In practice, different stakeholders weight the same links
differently, for example by carried traffic and by link length. Balancing these weightings
leads to \emph{multi-objective sum edge coloring}: each of $p$ objectives is a weighted sum of
the assigned slot indices, and the goal is the Pareto front of their trade-offs.

A single objective already makes the problem hard: minimum-sum edge coloring is APX-hard
even on bipartite graphs~\cite{marx}. The single-objective problem is well studied and can be
approximated by rounding a configuration linear program (LP)~\cite{hks11}. Multi-objective
coloring has received far less attention, and, to our knowledge, no earlier work treats sum
edge coloring with several weight vectors with certified guarantees.

More broadly, multi-objective combinatorial optimization offers no general way to tell how
good a returned front is. Heuristics such as NSGA-II~\cite{nsga2} handle large
instances, but quality indicators such as the hypervolume~\cite{zitzler} score their fronts
only against other fronts, usually those of other heuristics. A heuristic can thus beat its
competitors and still be far from the true front. Exact methods, such as the
$\varepsilon$-constraint method~\cite{haimes} and bound-set branch and
bound~\cite{ehrgott,gadegaard,adelgren}, compute the true front, but only for small instances.
Lower bound sets~\cite{ehrgott} can also judge a heuristic front without an exact solve, yet
two obstacles remain. First, bounds
from scalarized relaxations lie on or below the convex envelope of the front~\cite{gadegaard},
so its non-convex parts stay unresolved, however strong the relaxation. Second, a bound is
only as trustworthy as the floating-point solver and the code that produced it. Checkable
certificates resolve this for single-objective optimization~\cite{neumaier,mcconnell} and for
multi-objective MaxSAT~\cite{jabs}, but, to our knowledge, not for lower
bound sets of multi-objective integer programs.

What is missing is a proof of a front's
distance from the true front that holds at every trade-off level, reaches the non-convex parts,
scales to large networks, and can be checked without trusting the solver.

\begin{figure*}[t]\centering
\begin{tikzpicture}[font=\footnotesize, >={Stealth[length=2.2mm]},
  box/.style={draw=cink!60, rounded corners=2pt, align=center, inner sep=4pt, fill=white, line width=0.5pt},
  arr/.style={->, draw=cink!70, line width=0.6pt}]
\node[box, text width=2.3cm] (inst) at (0.15,0) {\textbf{instance}\\$G=(V,E)$\\weights $w_1,\dots,w_p$\\slots $k$};
\node[box, text width=4.2cm, fill=cblue!7, draw=cblue, line width=0.8pt] (lp) at (4.55,0)
  {\textbf{configuration LP at level $\varepsilon$}\\ $x_{e,s}$: edge $e$ in slot $s$\\
   cover rows, per-slot matching polytope\\ $\varepsilon$-rows $f_i\le\varepsilon_i$};
\node[box, text width=4.3cm, draw=cblue] (dual) at (10.1,1.15)
  {\textbf{dual}: exact integer evaluation\\ one tangent line of the bound\\ valid at every level};
\node[box, text width=4.3cm, draw=corange] (primal) at (10.1,-1.15)
  {\textbf{primal}: LP rounding\\ into matchings, then\\ Kempe-chain search\\ $\Rightarrow$ the returned front};
\node[box, text width=2.7cm] (proof) at (15.0,0)
  {\textbf{compare}\\ proven points;\\ pockets $\Rightarrow$\\ proof-carrying\\ branch and bound};
\node[box, text width=15.4cm, fill=caqua!7, draw=caqua] (chk) at (7.6,-3.15)
  {\textbf{proof-carrying}: the certifier stores every dual, ray and branch-and-bound leaf with named rows.
   An independent checker rebuilds each row from $G$, evaluates each bound in integers, checks that the
   leaves partition the space, and recomputes $\varepsilon$ and $q$, with no LP solver.};
\draw[arr] (inst) -- (lp);
\draw[arr] (lp.east) -- (dual.west);
\draw[arr] (lp.east) -- (primal.west);
\draw[arr] (dual.east) -- (proof.west);
\draw[arr] (primal.east) -- (proof.west);
\draw[arr, dashed] (lp.south) -- (lp.south |- chk.north);
\end{tikzpicture}
\caption{The certifying pipeline. Each LP dual yields one certified tangent line of the
bound, while LP rounding and a Kempe-chain search build the front. Where the bound and the
front meet, the LP proves points Pareto-optimal; where they leave a non-convex pocket, a
proof-carrying branch and bound closes it. A separate program checks every certificate.}
\label{fig:pipeline}
\end{figure*}
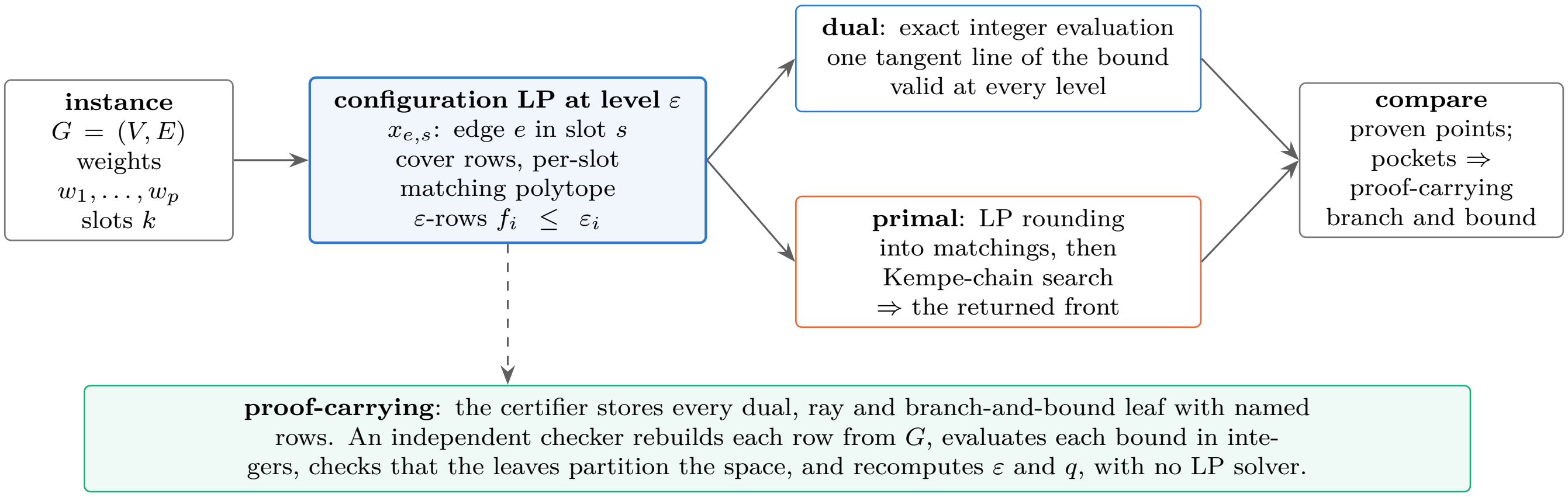

This paper provides such a proof for multi-objective sum edge coloring. Its core is the
configuration LP of Halld\'orsson, Kortsarz and Sviridenko~\cite{hks11}, extended with
constraints on the other objectives, which we read in three ways (Figure~\ref{fig:pipeline}).
Its duals, evaluated in exact arithmetic, bound the front from below; its fractional solutions,
rounded into colorings, build the front; and where the two meet, the LP proves points
Pareto-optimal. From the bound, we certify two numbers for any returned front
(Section~\ref{sec:cert}): a factor $1+\varepsilon$ within which it approximates every true
Pareto point~\cite{papyan}, and a lower bound $q$ on the fraction of the true hypervolume that
it captures. Unlike earlier bounds on heuristic fronts, ours is deterministic, covers
trade-offs that no weighted sum finds, and is checked by a separate program. To our knowledge,
this is the first multi-objective and certified treatment of sum edge coloring with several
weight vectors, the first independently checkable lower bound set for a multi-objective
integer program, and the first checked hypervolume ratio for any returned front, exact or not.

\paragraph{Contributions.}
\begin{enumerate}\itemsep0pt
\item[(i)] \emph{Exact tangent certificates.} Each LP dual, evaluated exactly, bounds the
whole front, not only the trade-off level at which it was computed, and is exported for
checking (Section~\ref{sec:bound}).
\item[(ii)] \emph{Kempe-chain Pareto local search.} Exact two-slot recolorings add trade-offs
that weighted sums and LP rounding miss (Section~\ref{sec:primal}).
\item[(iii)] \emph{The size of the non-convex gap.} We split the certified gap exactly into
front, non-convexity and relaxation parts. By the Shapley--Folkman lemma, the non-convex part
stays bounded under disjoint unions, so for $c$ disjoint copies its share of the hypervolume
decreases as $O(1/c)$ (Section~\ref{sec:gap}).
\item[(iv)] \emph{A proof-carrying branch and bound.} It searches only the pockets of the front
that the LP leaves open, and every leaf stores its own certificate. It proves the front exact
within the reference box on all $\nBnb$ SNDlib networks (Section~\ref{sec:bnb}).
\item[(v)] \emph{Independent checking.} A checker that shares no code with the certifier
verifies every bound and every branch-and-bound tree in exact integer arithmetic
(Section~\ref{sec:carry}).
\item[(vi)] \emph{Scale.} A first-order LP solver on a GPU, whose duals we evaluate exactly,
yields certified bounds for graphs with about $10^5$ edges (Sections~\ref{sec:gpu}
and~\ref{sec:scale}).
\end{enumerate}

Sections~\ref{sec:cert}--\ref{sec:proofs} develop the method, Section~\ref{sec:gap} analyzes
the certified gap, and Section~\ref{sec:carry} describes the checker. Section~\ref{sec:exp}
reports the computational study, Section~\ref{sec:disc} discusses cost and extensions, and
Section~\ref{sec:concl} concludes.

\section{Problem and Certified Quality}\label{sec:cert}
\subsection{Problem Statement}
Let $G=(V,E)$ be a graph with $m=|E|$ edges and maximum degree $\Delta$. Each edge $e$ takes
a slot $s(e)\in\{1,\dots,k\}$, and adjacent edges take different slots; we call such an
assignment a \emph{proper coloring}. Objective $i$ has integer weights
$w_i:E\to\mathbb{Z}_{>0}$ and cost
\[
f_i(s)=\sum_{e\in E}w_i(e)\,s(e),\qquad i=1,\dots,p .
\]
An instance consists of $G$, the $p$ weight vectors and the slot budget $k$. We set $k$ by the
theorems of Vizing and K\H{o}nig~\cite{vizing,konig}, which guarantee a proper coloring with
$k=\Delta$ slots if $G$ is bipartite and $k=\Delta+1$ slots otherwise. The \emph{Pareto
front} $F^\ast$ is the set of cost vectors of proper colorings that no other proper coloring
improves in one objective without a loss in another. All objective values are integers, so any
real lower bound $\beta$ on an objective can be replaced by $\lceil\beta\rceil$.

\subsection{Certified Quality Measures}
A returned front $F$ says nothing by itself about its distance from $F^\ast$. We measure this
distance with a proof. We compute a lower bound on the true front in the form of a region that
provably contains $F^\ast$, and we report two numbers that follow from this region.
\begin{itemize}\itemsep0pt
\item The \emph{certified multiplicative $\varepsilon$}: for every point $z\in F^\ast$, some
$y\in F$ has $y_i\le(1+\varepsilon)z_i$ for all $i$. Thus $F$ is a certified
$\varepsilon$-approximate Pareto set in the sense of Papadimitriou and
Yannakakis~\cite{papyan}. This number needs no reference point.
\item The \emph{certified hypervolume ratio} at a reference point $r$:
\begin{equation}\label{eq:sandwich}
\HV_{\mathrm{lo}}\le\HV(F^\ast,r)\le\HV_{\mathrm{hi}},\qquad q=\frac{\HV_{\mathrm{lo}}}{\HV_{\mathrm{hi}}},
\end{equation}
where $\HV(P,r)$ is the hypervolume that a point set $P$ dominates within
$r$~\cite{zitzler}. The number $q$ is a proven lower bound: $q=0.95$ means that $F$ captures
at least $95\%$ of the true hypervolume.
\end{itemize}
In these terms, $1-q=(\HV_{\mathrm{hi}}-\HV_{\mathrm{lo}})/\HV_{\mathrm{hi}}$ is the relative
hypervolume gap between a dual and a primal bound set. Adelgren and Gupte use this
gap in bi-objective branch and bound~\cite{adelgren}. Here we certify it for any returned
front, exact or not.

\subsection{Valid Bounds and Soundness}
For $p=2$, let $g^\ast(\tau)=\min\{f_1(s): s\text{ proper},\ f_2(s)\le\tau\}$ for real $\tau$,
with $\min\emptyset=+\infty$, so that the graph of $g^\ast$ is the lower boundary of the front.
Let $L_1$ and $L_2$ be positive lower bounds on $\min f_1$ and $\min f_2$. A non-increasing
function $B$ on the integers $t\ge L_2$ is a \emph{valid bound} if $B(t)\le g^\ast(t)$ for every
such $t$. $B$ may take the value $+\infty$ where no proper coloring has $f_2\le t$. The bound
region $R_B=\{(a,b): b\ge L_2,\ a\ge B(\lfloor b\rfloor)\}$ then contains $F^\ast$. We set
$\HV_{\mathrm{hi}}=\HV(R_B,r)$, computed cell by cell over the integers, and
$\HV_{\mathrm{lo}}=\HV(F,r)$.

\begin{proposition}[Soundness]\label{prop:sandwich}
If $B$ is valid, then $\HV_{\mathrm{lo}}\le\HV(F^\ast,r)\le\HV_{\mathrm{hi}}$ for every
reference point $r$. Let $t_{\max}$ be the largest $f_2$ of a returned point. With
\begin{align*}
\varepsilon_B&=\max_{\substack{t\in\mathbb{Z},\ L_2\le t\le t_{\max}+1\\ B(t)<\infty}}\ \min_{y\in F}\max\Bigl(\tfrac{y_1}{B(t)},\tfrac{y_2}{t}\Bigr),\\
\varepsilon&=\max\Bigl(\varepsilon_B,\ \min_{y\in F}\tfrac{y_1}{L_1}\Bigr)-1,
\end{align*}
every $z\in F^\ast$ has some $y\in F$ with $y\le(1+\varepsilon)z$.
\end{proposition}
\begin{proof}
Returned points are feasible, so $F^\ast$ weakly dominates each of them, and
$\HV_{\mathrm{lo}}\le\HV(F^\ast,r)$. Every $z\in F^\ast$ has $z_2\ge L_2$ and
$z_1\ge g^\ast(z_2)\ge B(z_2)$. Because $B$ is non-increasing, every $u\ge z$ has
$u_1\ge B(z_2)\ge B(\lfloor u_2\rfloor)$. Thus the region that $F^\ast$ dominates lies in
$R_B$, and $\HV(F^\ast,r)\le\HV(R_B,r)$.

For $\varepsilon$, first let $z_2\le t_{\max}+1$, and take $t=z_2\ge L_2$. The point
$(B(t),t)$ lies weakly below $z$, and the inner minimum gives a $y\in F$ with
$y\le(1+\varepsilon)(B(t),t)\le(1+\varepsilon)z$. If $z_2>t_{\max}+1$, the returned point of
smallest $f_1$ has $y_2\le t_{\max}<z_2$ and $y_1\le(1+\varepsilon)L_1\le(1+\varepsilon)z_1$.
No step uses a property of $r$.
\end{proof}

\subsection{Reference Points}
The point $r$ decides \emph{which} hypervolume $q$ bounds, never whether the bound holds. We
report $q$ at the conventional point $r=1.1\cdot\mathrm{nadir}(F)$. We also report it, as
$q_{\mathrm{norm}}$, at the normalized point
$r=\mathrm{nadir}(F)+0.1(\mathrm{nadir}(F)-\mathrm{ideal}(F))$, which gives less weight to the
empty space next to the front. The nadir and the ideal point are the componentwise maximum
and minimum of $F$. The certified $\varepsilon$ needs no reference point, and we report it
first.

\subsection{Extension to More Objectives}
For $p\ge3$, the bound is a function of the vector $(f_2,\dots,f_p)$, which we evaluate on a
grid of cells over the constrained objectives. A cell $\prod_{j\ge2}(a_j,b_j]$ gets the corner
$(\max(B(b),L_1),a_2{+}1,\dots,a_p{+}1)$, and it gets no corner if a Farkas certificate
(Proposition~\ref{prop:dual}) or a bound on another objective proves it empty. The
hypervolume part of Proposition~\ref{prop:sandwich} holds unchanged.

\section{The Configuration LP}\label{sec:bound}
One LP supplies the bound and much of the front. This section states the LP, describes how we
solve it, and shows how its floating-point duals become exact certificates, each of which
bounds the front at every trade-off level.

\subsection{LP Formulation}
Let $x_{e,s}$ be the fraction of edge $e$ in slot $s$, and let $E(U)$ be the set of edges
with both ends in $U\subseteq V$. For $\varepsilon=(\varepsilon_2,\dots,\varepsilon_p)$,
\begin{equation}\label{eq:lp}
\begin{alignedat}{2}
&\LB(\varepsilon)=\min\ \textstyle\sum_{e,s} s\,w_1(e)\,x_{e,s}\\
&\text{s.t.}\ \ \textstyle\sum_s x_{e,s}=1 &\quad& \forall e\\
&\hphantom{\text{s.t.}\ \ }\textstyle\sum_{e\ni v}x_{e,s}\le1 &\quad& \forall v,s\\
&\hphantom{\text{s.t.}\ \ }\textstyle\sum_{e\in E(U)}x_{e,s}\le\frac{|U|-1}{2} &\quad& \forall s,\ |U|\ge3\text{ odd}\\
&\hphantom{\text{s.t.}\ \ }\textstyle\sum_{e,s}s\,w_i(e)\,x_{e,s}\le\varepsilon_i &\quad& i=2,\dots,p\\
&\hphantom{\text{s.t.}\ \ }0\le x\le1 .
\end{alignedat}
\end{equation}

Every proper coloring with $f_i\le\varepsilon_i$ is a feasible 0/1 point, so
$\LB(\varepsilon)\le\min\{f_1:f_i\le\varepsilon_i\}$. By Edmonds'
theorem~\cite{edmonds-poly}, the rows of one slot describe exactly the convex hull $\PM$ of the
matchings of $G$. Hence~\eqref{eq:lp} is the projection of the configuration LP
of~\cite{hks11} onto $x_{e,s}=\sum_{M\ni e}z_{M,s}$, where $z_{M,s}$ is the variable of
matching $M$ and slot $s$. Compared with~\cite{hks11}, the LP here has weights, horizon $k$
and $\varepsilon$-rows for the other objectives. Without the $\varepsilon$-rows and with objective $f_i$, the same LP
gives the lower bound $L_i=\lceil\beta\rceil$ on $\min f_i$, where $\beta$ is the exact dual
bound of Proposition~\ref{prop:dual}.

\subsection{Odd-Set Separation}
We add the odd-set rows by separation. Padberg and Rao~\cite{padbergrao} build an auxiliary
graph for each slot, in which a violated row of the slot exists if and only if a minimum odd
cut has a value below $1$. Such a cut lies on a Gomory--Hu tree. We build this
tree with Gusfield's algorithm and add every violated row that the tree
exposes. The loop stops when no row is violated by more than $10^{-6}$. The LP solver
HiGHS~\cite{highs} solves each LP.

\subsection{Exact Duals and Tangent Lines}
A floating-point solution is not a proof. To turn the output of the solver into one, we use
the following bound, which holds for any dual vector with the required signs, optimal or
not~\cite{neumaier}.

\begin{proposition}[Exact dual bound]\label{prop:dual}
Write~\eqref{eq:lp}, possibly with some variables fixed, as
$\min\{c^\top x: \underline b\le Ax\le\overline b,\ l\le x\le u\}$ with $0\le l\le u\le1$.
Let $y$ have $y_r\le0$ on rows with only an upper bound, $y_r\ge0$ on rows with only a
lower bound, and any sign on equality rows. Let $b_r$ be the finite bound of row $r$ that
$y_r$ prices, and let $d=c-A^\top y$. Then the LP value is at least
\[
\beta(y;\varepsilon)=\textstyle\sum_r y_r b_r+\sum_{e,s}\min\bigl(d_{e,s}l_{e,s},\,d_{e,s}u_{e,s}\bigr).
\]
If $\beta(y;\varepsilon)>0$ for $c=0$, then the LP is infeasible.
\end{proposition}
\begin{proof}
For feasible $x$, the sign conditions give $y^\top Ax\ge y^\top b$. Hence
$c^\top x=y^\top Ax+d^\top x\ge y^\top b+d^\top x\ge\beta(y)$, because $l\le x\le u$. With
$c=0$, a feasible $x$ gives $0\ge\beta(y)$.
\end{proof}
\noindent
Without fixings, $l=0$ and $u=1$, and the last sum is $\sum_{e,s}\min(0,d_{e,s})$.

We round the duals of the solver toward zero to multiples of $2^{-20}$, set every entry with a
wrong sign to zero, and evaluate $\beta$ in exact integer arithmetic. When an LP is
infeasible, the same evaluation with $c=0$ applies to the dual ray of the solver, and a
positive value is a Farkas certificate. Such a level $\varepsilon$ gives
$B(t)=+\infty$ for every $t\le\varepsilon$, and every infinite value of $B$ comes from such a
certificate.

The constraint matrix and the signs do not depend on $\varepsilon$, and $\beta$ is affine in
the right-hand side. One dual therefore bounds the front at every level, not only at the level
where the solver computed it.

\begin{proposition}[Tangent lines]\label{prop:tangent}
Let $y$ be a dual with the required signs, evaluated at level $\varepsilon_a$ ($p=2$), and let
$y_{\mathrm{res}}\le0$ be its entry on the $\varepsilon$-row $f_2\le\varepsilon$. Then for every $t$,
$\beta(y;t)=\beta(y;\varepsilon_a)+y_{\mathrm{res}}(t-\varepsilon_a)\le g^\ast(t)$. Hence
\[
B(t)=\max\Bigl(L_1,\ \max_a\bigl\lceil\beta(y_a;\varepsilon_a)+y_{a,\mathrm{res}}(t-\varepsilon_a)\bigr\rceil\Bigr)
\]
is a valid bound for any set of stored duals $y_a$.
\end{proposition}
\begin{proof}
Apply Proposition~\ref{prop:dual} at level $t$ with the same $y$. Only the term
$y_{\mathrm{res}}b$ of the $\varepsilon$-row changes, from $y_{\mathrm{res}}\varepsilon_a$ to
$y_{\mathrm{res}}t$.
\end{proof}
\noindent
Consequently, every LP of form~\eqref{eq:lp} that the method solves, at any level and for any
purpose, adds a line to $B$. The same maximum also takes the weighted-sum lines of
Section~\ref{sec:gpu}, the layer-cake lines of Section~\ref{sec:lc}, which we use at scale,
and the values of proven branch-and-bound steps (Section~\ref{sec:bnb}). Each term is a valid
bound and is non-increasing in $t$, so $B$ is valid and non-increasing. For $p\ge3$, the same
argument gives tangent planes.

The multiplier $y_{\mathrm{res}}$ is the classical trade-off rate of the
$\varepsilon$-constraint problem. Proposition~\ref{prop:tangent} turns this quantity into a certificate: once evaluated exactly, the rate bounds the
whole front, and the line can be exported for an independent check.

\subsection{Level Placement}
The LP value $\LB(t)$ is convex and non-increasing in $t$. Between two solved levels $a<b$, the
chord through $(a,\LB(a))$ and $(b,\LB(b))$ lies above $\LB$, while the tangent lines of
Proposition~\ref{prop:tangent} lie below it. The area between the chord (capped at $r_1$) and
the current $B$ thus estimates how much a further level in $(a,b)$ can reduce
$\HV_{\mathrm{hi}}$. This is the idea of sandwich algorithms, which approximate a convex curve
between outer tangents and inner chords.

We first solve $N_0=8$ equally spaced levels. We then repeatedly solve the level at the
largest gap within the segment of largest area, and we stop when the total area falls below
$10^{-4}$ times the estimated hypervolume, or after $24$ levels. The rule decides only where
to solve; it does not affect validity.

\subsection{The Layer-Cake Bound}\label{sec:lc}
Write $s(e)=\sum_{j=0}^{k-1}\mathbf{1}[s(e)>j]$, and let $S_j$ be the set of edges in slots
$\le j$, a union of $j$ matchings. An upper bound $W_j$ on $w(S_j)$ gives the combinatorial
bound $\sum_j(\sum_e w(e)-W_j)$, and its fractional form uses
$\max\{w\cdot y: y\in j\PM\cap[0,1]^E\}$. For every multiplier of the $\varepsilon$-row, the
configuration LP is at least as strong as this \emph{layer-cake} bound, because
$y_j=\sum_{s\le j}x_{\cdot,s}\in j\PM$ for every feasible $x$ of~\eqref{eq:lp}.

The layer-cake bound has $m$ variables per layer instead of $mk$, and we keep it as an
additional source of valid lines at scale. For a blend $w_1+\lambda w_2$ with $\lambda\ge0$,
its value $LC(\lambda)$ is a lower bound on $f_1+\lambda f_2$ and gives the line
$f_1\ge LC(\lambda)-\lambda t$ whenever $f_2\le t$.

\subsection{Exact Duals from First-Order Solvers}\label{sec:gpu}
At scale (Section~\ref{sec:scale}), we also solve the weighted-sum form
$\min\sum_{e,s}s\,(a\,w_1(e)+b\,w_2(e))\,x_{e,s}$ over the cover and vertex-slot rows.
Restarted primal-dual first-order methods such as PDLP~\cite{pdlp} handle LPs of this size,
but they return only approximate primal-dual pairs. We run the core of PDLP, a restarted
primal-dual hybrid gradient method, on a GPU, with diagonal equilibration, adaptive restarts
and primal-weight updates.
Above $mk=4\cdot10^5$, its lines and the layer-cake lines replace the CPU solver.

Soundness needs no convergence. The dual of any iterate, rounded and evaluated by
Proposition~\ref{prop:dual}, gives a valid inequality $af_1+bf_2\ge L_{ab}$ for integers $a>0$
and $b\ge0$. Hence $f_1\ge(L_{ab}-bt)/a$ whenever $f_2\le t$, and each blend $(a,b)$ gives one
certified line. An approximate solver thus produces exact bounds.

\section{Front Generation}\label{sec:primal}
The bound shows where the front cannot lie; the generators of this section find where it
does. A proper coloring \emph{is} a partition of $E$ into at most $k$ matchings, and all of our
generators build colorings from matchings. Whatever its source, a coloring must pass a check
before it enters the front. It must cover every edge once, use only slots in
$\{1,\dots,k\}$ and be proper, and its stored objective vector must equal the vector
recomputed from the coloring. The certificate is therefore sound for any front generator.

\paragraph{Matching peels.} For a blend $w_\alpha=\sum_i\alpha_iw_i$, slot~1 gets a
maximum-weight matching, whose edges we then remove. Slot~2 gets a maximum-weight matching of
the remaining graph, and so on (\emph{greedy peel}). The \emph{saturating peel} additionally
requires each round to cover every vertex of current maximum degree, so that $\Delta$
decreases by one per round. By K\H{o}nig's theorem, such a matching exists in every round on
bipartite graphs~\cite{konig}; on other graphs, the round covers as many of these vertices as
possible (Proposition~\ref{prop:sat}). One maximum-weight matching computation per round
suffices:

\begin{proposition}[One blossom per round]\label{prop:sat}
Let $D$ be the set of vertices of maximum degree, $c\ge0$ integer edge weights and
$\Gamma>\sum_ec_e$. A maximum-weight matching for $c'_e=c_e+\Gamma\,|e\cap D|$ covers $D$ if
and only if some matching covers $D$. It is then a maximum-weight matching for $c$ among the
matchings that cover $D$.
\end{proposition}
\begin{proof}
For every matching $N$, $c'(N)=c(N)+\Gamma\,|D\cap V(N)|$ and $0\le c(N)<\Gamma$. Thus $c'$
orders matchings first by the number of covered vertices of $D$ and then by $c$.
\end{proof}
\noindent
At $p=2$, the blends are $w_1+\lambda w_2$ with $\lambda=0$ and $59$ geometrically spaced
values in $[0.02,200]$. At $p\ge3$, they are the integer points of
$\{0,\dots,6\}^p\setminus\{0\}$.

\paragraph{LP rounding.} At every solved level, we peel the fractional $x$ slot by slot. The
matching of slot $s$ is a maximum-weight matching for one of three weights: $x_{e,s}$, the
prefix mass $\sum_{t\le s}x_{e,t}$, or the prefix mass plus the saturating bonus of
Proposition~\ref{prop:sat}.

\paragraph{Kempe-chain Pareto local search.} Weighted sums and LP rounding find supported
points. To reach the unsupported points between them, we search locally. For two slots
$a<b$, the edges in slots $a$ and $b$ form disjoint paths and even cycles, the \emph{Kempe
components}. Swapping $a$ and $b$ on a component $C$ keeps the coloring proper and changes $f$
by the vector $d(C)$ with $d_i(C)=(b-a)\bigl(w_i(C_a)-w_i(C_b)\bigr)$, where $C_a$ and $C_b$
are the parts of $C$ in slots $a$ and $b$. Because the components are independent, the best
recoloring of two slots has a closed form.

\begin{proposition}[Exact two-slot step]\label{prop:kempe}
Fix all slots other than $a,b$, and let $\alpha\ge0$ be any weight vector. Among the
recolorings of slots $a,b$, the recoloring that swaps exactly the components with
$\alpha\cdot d(C)<0$ minimizes $\alpha\cdot f$.
\end{proposition}
\begin{proof}
Each component has exactly two proper colorings with slots $a$ and $b$: the current one and the
swapped one. Thus every proper recoloring swaps a set of components, and $\alpha\cdot f$ changes
by the sum of $\alpha\cdot d(C)$ over that set.
\end{proof}
\noindent
Kempe chains and Pareto local search are standard tools; we use them through the exact two-slot view of
Proposition~\ref{prop:kempe}. The search keeps an archive of non-dominated colorings and
explores each archived coloring once, in first-in, first-out order. Its moves are
single-component swaps and the exact two-slot steps of Proposition~\ref{prop:kempe} for the
blends of the peels. A candidate enters the archive when no archived coloring weakly dominates
it, and it then removes the archived colorings that it dominates. The search starts from the
front of the peels and the roundings.

The search stops when its queue is empty or after a fixed number of component evaluations
($\kempeBudget$ at $p=2$). The budget is a count, not a time, so every run is deterministic.
One component evaluation costs time linear in the size of the component.

\section{Pareto-Optimality Proofs}\label{sec:proofs}
Where the bound meets the front, the LP proves that a point is Pareto-optimal.

\begin{proposition}[LP-certified Pareto points]\label{prop:proof}
Let $z$ be the objective vector of a proper coloring. If for every $i$ the ceiling of a
certified lower bound on $\min\{f_i: f_j\le z_j,\ j\ne i\}$ is at least $z_i$, then
$z\in F^\ast$.
\end{proposition}
\begin{proof}
A proper coloring with cost vector $y\le z$ and $y_i<z_i$ would satisfy $f_j\le z_j$ for
$j\ne i$, hence $y_i\ge z_i$, a contradiction.
\end{proof}
\noindent
Where the stored tangent lines do not already prove a point, the point gets its own proof LP.

\subsection{Proof-Carrying Branch and Bound}\label{sec:bnb}
Between two front points, the bound can leave a non-convex pocket that no scalarized
relaxation closes (Section~\ref{sec:gap}). We search these pockets by branch and bound, and
every node of the search carries its own proof.

Let the returned front be $y^1,\dots,y^n$ with $f_1$ increasing, and let
$\Omega_r=\{z: z_1<r_1,\ z_2<r_2\}$ be the reference box. The front is \emph{exact within the
box}, $F\cap\Omega_r=F^\ast\cap\Omega_r$, if and only if every \emph{step} is closed and two
end conditions hold. Step $j<n$ is closed if $\min\{f_1: f_2\le y^j_2-1\}\ge y^{j+1}_1$. The
end conditions are that no proper coloring in $\Omega_r$ has $f_1<y^1_1$, and that none has
$f_2<y^n_2$. If also $L_1\ge y^1_1$ and $L_2\ge y^n_2$, then $F=F^\ast$.

A step is already closed when $B(y^j_2-1)\ge y^{j+1}_1$. We close the end conditions in the
same way, as steps with the targets $y^1_1$ and $r_1$. The remaining steps are the
\emph{pockets}. We close a pocket by a depth-first branch and bound on~\eqref{eq:lp} with the
level $\varepsilon=y^j_2-1$ and variable fixings $x_{e,s}\in\{0,1\}$. A node becomes a leaf in
two cases: its exact bound under the fixings is at least the incumbent value, or a Farkas ray
under the fixings proves it empty.

If the LP solution is integral, it is a proper coloring, and it becomes a new front point when
it improves on the target of the step. The new point divides its step into two steps, which we
close in the same way. In all other cases, we branch on the unfixed variable closest to
$\frac12$.

\begin{proposition}[Leaf partition]\label{prop:bnb}
Suppose that the fixing sets of the leaves of a step partition
$\{0,1\}^{E\times\{1,\dots,k\}}$. Suppose also that every dual leaf has an exact bound at least
$v$ under its fixings. Finally, suppose that every Farkas leaf has a ray of exact positive
value. Then
$\min\{f_1: f_2\le\varepsilon\}\ge v$.
\end{proposition}
\begin{proof}
Each proper coloring lies in exactly one leaf. In a dual leaf, its $f_1$ is at least the leaf
bound, hence at least $v$, by Proposition~\ref{prop:dual} with the fixed columns as bounds. A
Farkas leaf contains no proper coloring.
\end{proof}
\noindent
Each leaf stores its fixings by (edge, slot) and its integer dual, and each new front point
stores its coloring. A step proven with value $v$ raises $B(t)$ to at least $v$ for every
$t\le\varepsilon$.

\paragraph{Schedule.} Once the front is fixed, the steps are independent. A proven step stays
proven when other steps add points, because new points only lower the targets. A pool of
workers therefore processes the steps in parallel, one task per worker. After a worker expands
$5000$ nodes of a step, it returns its closed leaves and its unexplored depth-first stack.
Because the closed leaves and the stack nodes always partition the root of the step, the stack
nodes become independent tasks for idle workers, and each task starts from the best known
incumbent.

In our runs, every step closed within this limit. Every new front point starts a short
deterministic Kempe search ($2\cdot10^7$ component evaluations), and the points that this
search finds lower the targets of the open steps.

\paragraph{Relation to two-phase methods.} Like the second phase of two-phase methods, which
search only between adjacent supported points, our branch and bound searches only the pockets
that the LP leaves open. Our difference lies in the output. Every leaf stores
its fixings and its certificate, so the bound set and the proof of exactness become objects
that a separate program checks.

\section{Certified Gap Decomposition}\label{sec:gap}
The certified gap $\HV_{\mathrm{hi}}-\HV_{\mathrm{lo}}$ has three sources: a front that misses
points, a relaxation that is too weak, and a true front that is not convex. This section
shows that no scalarized relaxation removes the third source, splits the gap exactly into the
three sources when the exact front is known, and bounds the third under disjoint unions.

Let $\check g(t)=\min\{a:(a,b)\in\mathrm{conv}(F^\ast+\mathbb{R}^2_+),\ b\le t\}$ be the lower
convex envelope of the true front.

\begin{proposition}[Convex envelope]\label{prop:conv}
Let $P\supseteq\mathrm{conv}(X)$ be any relaxation of the set
$X\subseteq\{0,1\}^{E\times\{1,\dots,k\}}$ of proper colorings. Let $\beta_P(t)$ be its bound
on $\min\{f_1:f_2\le t\}$, from an $\varepsilon$-row or through weighted sums. Then
$\beta_P(t)\le\check g(t)$ for every $t$. Hence every bound $B$ of the first phase satisfies
$B(t)\le\lceil\check g(t)\rceil$.
\end{proposition}
\begin{proof}
Because the objectives are linear, $f(\mathrm{conv}(X))=\mathrm{conv}(f(X))$, and
$F^\ast\subseteq f(X)\subseteq F^\ast+\mathbb{R}^2_+$. Thus $\min\{f_1:f_2\le t\}$ over
$\mathrm{conv}(X)$ is $\check g(t)$, and over $P$ it is at most that. A weighted sum gives a
line that is valid for $\mathrm{conv}(f(X))$, so the line lies below $\check g$, and so does
the maximum of such lines. The first-phase $B$ is the ceiling of such values. It is $+\infty$
only where $P$, and hence $\mathrm{conv}(X)$, has no point with $f_2\le t$.
\end{proof}
\noindent
Gadegaard et al.\ observed that LP bound sets with cuts reach at most the convex hull of the
front~\cite{gadegaard}. Proposition~\ref{prop:conv} states this limit for any relaxation used
through $\varepsilon$-rows or weighted sums. Since no such relaxation closes the non-convex
part, we close it by branching (Section~\ref{sec:bnb}).

\begin{figure*}[t]\centering
\includegraphics[width=\textwidth]{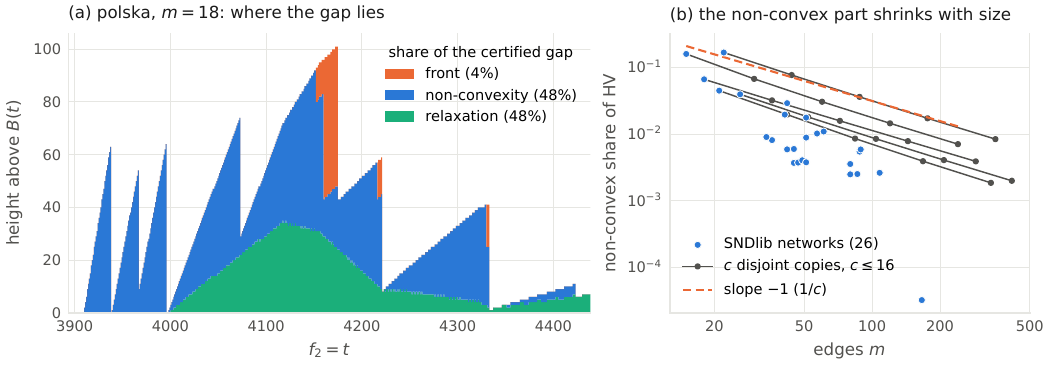}
\caption{\textbf{(a)} The certified gap on the SNDlib network polska at
$r=1.1\cdot\mathrm{nadir}(F)$, drawn above the bound $B$. At each $f_2=t$, the figure stacks
the heights $\lceil\check g\rceil-B$ (relaxation), $g^\ast-\lceil\check g\rceil$
(non-convexity) and $g_F-g^\ast$ (front), where $g_F$ is the staircase of the returned front,
so the area of each band is that part of $\HV_{\mathrm{hi}}-\HV_{\mathrm{lo}}$. Each blue
triangle is a non-convex pocket between two exact front points (Proposition~\ref{prop:conv}).
\textbf{(b)} Non-convex share of the true hypervolume at the normalized reference point
against the number of edges, for the $\nAttr$ SNDlib networks with exact fronts and for
$c=1,2,4,8,16$ disjoint copies of $\nSfNets$ of them, with the $1/c$ rate of
Proposition~\ref{prop:sf}.}
\label{fig:gap}
\end{figure*}

When the exact front is known, the certified gap before branching splits band by band into
three non-negative parts,
\begin{align*}
\HV_{\mathrm{hi}}-\HV_{\mathrm{lo}}
={}&\underbrace{\HV(F^\ast)-\HV_{\mathrm{lo}}}_{\text{front}}
+\underbrace{\HV(\lceil\check g\rceil)-\HV(F^\ast)}_{\text{non-convexity}}\\
&+\underbrace{\HV_{\mathrm{hi}}-\HV(\lceil\check g\rceil)}_{\text{relaxation}},
\end{align*}
where $\HV(h)$ of a function $h$ is the hypervolume of
$\{(a,b): b\ge L_2,\ a\ge h(\lfloor b\rfloor)\}$ within $r$. A better front closes the front
part, and a stronger relaxation closes the relaxation part. Branching closes the non-convex
part, which lies above every bound from $\varepsilon$-rows or weighted sums
(Proposition~\ref{prop:conv}). Figure~\ref{fig:gap}(a) shows the three parts on one network.

How large can the non-convex part be? The Shapley--Folkman lemma~\cite{starr} answers
this question for disjoint unions. Consider a disjoint union
$G=G_1+\dots+G_c$ of subgraphs that share the $k$ slots. The colorings of the subgraphs combine
freely, and $F^\ast(G)$ is the non-dominated part of the Minkowski sum of the fronts $F_i^\ast$
of the subgraphs. Let $g_i^\ast$ and $\check g_i$ be the functions $g^\ast$ and $\check g$ of
$G_i$, and let $\delta_i=\sup_\tau\bigl(g_i^\ast(\tau)-\check g_i(\tau)\bigr)$, over real
$\tau$ with $g_i^\ast(\tau)<\infty$, be the largest vertical non-convexity of subgraph $i$.

\begin{proposition}[Non-convexity of disjoint unions]\label{prop:sf}
For every $t\ge\min f_2$, $g^\ast(t)-\check g(t)\le\delta_{(1)}+\delta_{(2)}$, the sum of the
two largest $\delta_i$ (with $\delta_{(2)}=0$ if $c=1$). With $p$ objectives, the bound is the
sum of the $p$ largest.
\end{proposition}
\begin{proof}
The convex hull of a Minkowski sum is the sum of the hulls. Thus a minimizer $z$ of
$\check g(t)$ lies in $\sum_i\mathrm{conv}(F_i^\ast+\mathbb{R}^2_+)$. By the Shapley--Folkman
lemma~\cite{starr} in $\mathbb{R}^2$, we can write $z=x_1+\dots+x_c$ with
$x_i\in\mathrm{conv}(F_i^\ast+\mathbb{R}^2_+)$, such that at most two $x_i$ lie outside
$F_i^\ast+\mathbb{R}^2_+$.

For such an $x_i=(a_i,b_i)$, the front point $y_i$ of $F_i^\ast$ that attains $g_i^\ast(b_i)$
has $y_{i,2}\le b_i$ and $y_{i,1}\le\check g_i(b_i)+\delta_i\le a_i+\delta_i$. Each other
$x_i$ has a point $y_i$ of $F_i^\ast$ that weakly dominates it. The sum of the $y_i$ is the
objective vector of a proper coloring of $G$ with $f_2\le t$ and
$f_1\le\check g(t)+\delta_{(1)}+\delta_{(2)}$. In $\mathbb{R}^p$ the lemma leaves at most $p$
summands outside.
\end{proof}
\noindent
Suppose that a constant bounds every $\delta_i$ and that the front extents grow linearly in
$c$. Then the non-convex area grows at most linearly in $c$, while the hypervolume grows like
$c^2$, so the non-convex share is $O(1/c)$. Exact fronts of $c$ disjoint copies of each of
$\nSfNets$ SNDlib networks, built by Minkowski doubling, follow this rate
(Figure~\ref{fig:gap}(b)). With every doubling, the non-convex share at the normalized
reference point changes by a factor between $\sfRatioMin$ and $\sfRatioMax$, where the $1/c$
rate gives $0.5$. On abilene, it falls from $\sfAbileneOne$ at $c=1$ to $\sfAbileneLast$ at
$c=\sfCMax$.

This suggests that branching matters mainly on small instances, where it is cheap, and the
SNDlib networks agree (Section~\ref{sec:snd}).

\section{Proof-Carrying Certificates}\label{sec:carry}
Propositions~\ref{prop:sandwich}--\ref{prop:tangent}, \ref{prop:proof} and~\ref{prop:bnb}
make the certificate valid, provided that the code that applies them has no errors. To make
validity independent of that code, the certifier stores every bound in a form that a short
program checks. This follows the idea of certifying algorithms~\cite{mcconnell}.

\paragraph{Certificate file.} Each LP has one record, which holds the level, the objective,
the claimed ceiling and the nonzero duals as integer multiples of $1/Q$ with $Q=2^{20}$. Each
dual carries a row name that identifies the row from the instance alone. Infeasible LPs store
the dual ray, and weighted-sum records store their blend. For each proven step, a
branch-and-bound file stores every leaf with its fixings and its dual or ray, together with a
coloring for every new front point.

The name of a cover row is an edge, and the name of a vertex-slot row is a vertex and a slot.
The name of an odd-set row is a slot and a vertex set, and the name of an $\varepsilon$-row is
an objective.

\paragraph{Checker.} The checker reads the instance, the certificate and the stored front.
It shares no code with the certifier: it imports no LP solver and none of the bound or front
code. It rebuilds every named row from the graph; an odd set must have odd size, and its edge
set comes from the graph. The checker verifies the sign of every dual, computes $Q\,\beta$ in
integers at the level of the record, and compares it with the claimed ceiling.

The checker also verifies every Farkas ray and rebuilds $B$ from all tangent lines
(Proposition~\ref{prop:tangent}). Its own sweep recomputes $\HV_{\mathrm{hi}}$,
$\HV_{\mathrm{lo}}$, $q$ and $\varepsilon$, with bounds in exact integer arithmetic and areas
in double precision. It verifies the proofs of the proven points, and for $p\ge3$ it evaluates
every tangent plane on the cells of the bound. A separate artifact verifier checks every
witness coloring of every front.

For a branch-and-bound file, the checker verifies every leaf under its fixings and checks
recursively that the fixing sets of each step partition the space. For this, every leaf must
fix a common variable, and the leaves with that variable fixed to $0$, and those with it fixed
to $1$, must each partition their subspace. The checker also verifies the coloring of every new
point and recomputes $q$ after branching.

\paragraph{Results.} The checker accepts all $\nCertsCorpusChecked$ bi-objective
certificates of the benchmark instances and all $\nPobjFilesChecked$ $p$-objective certificate
files ($\nPobjCertsChecked$ certificates). It also accepts the $\nScaleChecked$ scale
certificates, the $\nVarChecked$ weight-variant certificates and all $\nBnbFilesChecked$
branch-and-bound files ($\nTreesChecked$ trees, $\nLeavesChecked$ leaves). The verifier
accepts all $\nCorpusVerified$ benchmark artifacts. A second run over all benchmark instances
reproduces all $\nIdentical$ artifacts exactly, including bounds, levels, fronts, proven
points, ablations and work counts.

To test the checker itself, we apply $\nForgeries$ forgeries to certificates of all three
kinds. Some forgeries raise a claimed $q$, a claimed ceiling or a proven value, or lower an
$\varepsilon$. Others change a dual or a leaf dual, or add an unbacked proven point. The rest
remove a leaf, flip a fixing, forge the coloring of a new point, or change an instance weight.
The checker rejects every one of them.

\section{Computational Results}\label{sec:exp}
\paragraph{Setup.} We use three corpora: $\nSyn$ synthetic graphs, $\nPub$ public graphs and
$\nSnd$ SNDlib networks, $\NInst$ benchmark instances in total. The synthetic graphs are
random geometric (RGG), Erd\H{o}s--R\'enyi (ER), Barab\'asi--Albert (BA), Watts--Strogatz
(WS) and random $d$-regular (REG$d$) graphs, a $30\times30$ grid and a torus. The number in
each name is the approximate number of edges (of vertices for the grid), and RGG\_1500b is a
second random geometric graph with 1500 edges. Synthetic and public instances carry integer
weights drawn uniformly from $\{1,\dots,20\}$.

Each first-phase run on the corpora uses one core of a two-socket Intel Xeon Silver 4314. The
branch and bound (Section~\ref{sec:bnb}) uses a pool of workers, and the scale runs
(Section~\ref{sec:scale}) use parallel jobs and a GPU. We report the cost of each stage as
machine-independent work counts: LP solves, separation rounds, matching computations, Kempe
component evaluations and branch-and-bound nodes.

The software is Python~3.9 with HiGHS~1.14. It uses rustworkx~0.17 for the matchings and
OR-Tools~9.15 for the maximum flows of the Gomory--Hu trees. A C++ engine runs the Kempe search,
and PyTorch~2.6 runs the first-order solver on an NVIDIA RTX~5000 Ada GPU. For the matchings,
we scale the weights by a constant and perturb them by a fixed per-edge integer. Every
maximum-weight matching for the perturbed weights is then one for the original weights, and
ties between equally heavy matchings break the same way in every run.

\subsection{Bi-Objective Benchmarks}
Table~\ref{tab:bi} lists the $\nSyn$ synthetic instances ($m$ up to $\mMaxSyn$) and the
$\nPub$ public graphs, which come from the DIMACS coloring benchmarks~\cite{dimacs}, the
Stanford GraphBase~\cite{knuth} and the karate club network~\cite{zachary}. The certified
$\varepsilon$ averages $\epsMeanSyn\%$ on the synthetic and $\epsMeanPub\%$ on the public
instances, and it never exceeds $\epsMaxBi\%$. At $r=1.1\cdot\mathrm{nadir}(F)$, $q$ averages
$\qMeanSyn$ and $\qMeanPub$; at the normalized point, it averages $\qNormMeanSyn$ and
$\qNormMeanPub$.

\begin{table}[!t]\centering\footnotesize
\setlength{\tabcolsep}{2.0pt}
\begin{tabular}{lrrrrrrr}
\toprule
instance & $m$ & $k$ & $|F|$ & $\varepsilon$ (\%) & $q_{\mathrm{norm}}$ & $q$ & no Kempe \\
\midrule
BA\_1000 & 996 & 70 & 9032 & 0.14 & 0.9981 & \textbf{0.9988} & 0.9917 \\
GRID\_900 & 1740 & 4 & 2796 & 0.40 & 0.9540 & \textbf{0.9767} & 0.9587 \\
ER\_1200 & 1184 & 26 & 10\,224 & 0.42 & 0.9834 & \textbf{0.9880} & 0.9789 \\
ER\_600 & 630 & 19 & 5845 & 0.45 & 0.9788 & \textbf{0.9845} & 0.9719 \\
TORUS\_1058 & 1058 & 5 & 1892 & 0.63 & 0.9637 & \textbf{0.9831} & 0.9558 \\
RGG\_2000 & 2000 & 16 & 9205 & 0.72 & 0.9555 & \textbf{0.9690} & 0.9590 \\
RGG\_1000 & 1000 & 18 & 5937 & 0.73 & 0.9594 & \textbf{0.9715} & 0.9610 \\
RGG\_250 & 250 & 15 & 1370 & 0.75 & 0.9703 & \textbf{0.9793} & 0.9628 \\
RGG\_1500b & 1500 & 16 & 6913 & 0.78 & 0.9488 & \textbf{0.9632} & 0.9523 \\
REG3\_1500 & 1500 & 4 & 1117 & 0.78 & 0.9438 & \textbf{0.9768} & 0.9495 \\
RGG\_750 & 750 & 17 & 4775 & 0.81 & 0.9510 & \textbf{0.9668} & 0.9528 \\
RGG\_500 & 500 & 16 & 3222 & 0.83 & 0.9640 & \textbf{0.9729} & 0.9577 \\
REG5\_1000 & 1000 & 6 & 301 & 1.32 & 0.8881 & \textbf{0.9257} & 0.9227 \\
REG4\_1000 & 1000 & 5 & 264 & 1.60 & 0.8288 & \textbf{0.9022} & 0.8946 \\
WS\_1000 & 1000 & 8 & 2216 & 1.60 & 0.9284 & \textbf{0.9585} & 0.9215 \\
\midrule
karate & 78 & 18 & 697 & 0.05 & 0.9996 & \textbf{0.9998} & 0.9913 \\
anna & 493 & 72 & 11\,440 & 0.09 & 0.9989 & \textbf{0.9993} & 0.9925 \\
myciel6 & 755 & 48 & 12\,643 & 0.18 & 0.9944 & \textbf{0.9958} & 0.9871 \\
david & 406 & 83 & 8603 & 0.19 & 0.9935 & \textbf{0.9956} & 0.9865 \\
lesmis & 254 & 37 & 3260 & 0.19 & 0.9949 & \textbf{0.9965} & 0.9792 \\
myciel5 & 236 & 24 & 3052 & 0.21 & 0.9941 & \textbf{0.9956} & 0.9824 \\
jean & 254 & 37 & 3436 & 0.23 & 0.9962 & \textbf{0.9963} & 0.9824 \\
queen8\_8 & 728 & 28 & 11\,562 & 0.25 & 0.9906 & \textbf{0.9932} & 0.9840 \\
huck & 301 & 54 & 4872 & 0.28 & 0.9919 & \textbf{0.9932} & 0.9816 \\
queen6\_6 & 290 & 20 & 2872 & 0.36 & 0.9880 & \textbf{0.9912} & 0.9792 \\
queen7\_7 & 476 & 25 & 7000 & 0.42 & 0.9800 & \textbf{0.9856} & 0.9748 \\
queen9\_9 & 1056 & 33 & 14\,294 & 0.48 & 0.9846 & \textbf{0.9889} & 0.9799 \\
miles250 & 387 & 17 & 2285 & 0.61 & 0.9720 & \textbf{0.9816} & 0.9670 \\
myciel4 & 71 & 12 & 379 & 0.66 & 0.9868 & \textbf{0.9918} & 0.9742 \\
games120 & 638 & 14 & 4525 & 1.33 & 0.9653 & \textbf{0.9763} & 0.9639 \\
miles500 & 1170 & 39 & 12\,022 & 1.36 & 0.9802 & \textbf{0.9865} & 0.9776 \\
\bottomrule
\end{tabular}

\caption{Certified bi-objective quality, synthetic instances first, then public benchmarks.
$k$: slots. $|F|$: size of the returned front. $\varepsilon$: certified multiplicative
$\varepsilon$ (Proposition~\ref{prop:sandwich}). $q_{\mathrm{norm}}$ and $q$: certified
hypervolume ratio at the normalized point and at $r=1.1\cdot\mathrm{nadir}(F)$. ``No
Kempe'': $q$ of the front before the Kempe search, with the same bound and reference point.}
\label{tab:bi}
\end{table}

\begin{figure}[t]\centering
\includegraphics[width=\columnwidth]{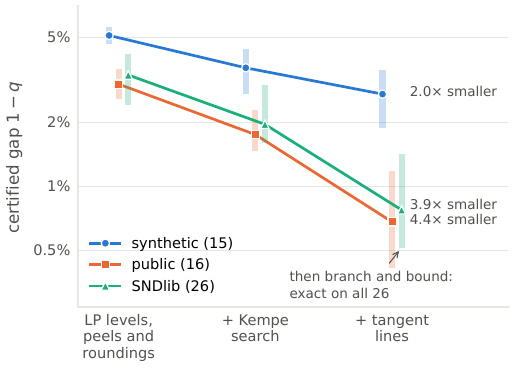}
\caption{Median certified gap $1-q$ per corpus (bars: interquartile range) at three stages.
The first stage is the front of the matching peels and LP roundings, with the staircase of the
solved levels as bound. The second stage adds the Kempe search, and the third stage adds the
tangent lines (the full method). Each stage keeps or narrows the gap. Labels: the median
factor per instance from the first stage to the full method. On SNDlib, the branch and bound
then proves the front exact within the reference box on all $\nBnb$ networks
(Section~\ref{sec:bnb}).}
\label{fig:buildup}
\end{figure}

\paragraph{Ablations.} Figure~\ref{fig:buildup} adds the components one at a time. The first
stage uses the LP levels with the matching peels and roundings, and the last stage is the full
method. From the first stage to the last, the certified gap shrinks by a median factor of
$\buildupSyn$, $\buildupPub$ and $\buildupSnd$ per instance (synthetic, public, SNDlib).
Removing one component at a time (same run, reference point and bound) gives the following
mean $q$.
\begin{itemize}\itemsep0pt
\item \emph{Tangent lines.} With the staircase of the solved levels in place of $B$, the mean
$q$ is $\qStairMeanSyn$, $\qStairMeanPub$ and $\qStairMeanSnd$. The tangent lines raise $q$ on
every instance, without additional LP solves.
\item \emph{Kempe search.} Before the Kempe search, the mean $q$ is $\qPreKempeMeanSyn$,
$\qPreKempeMeanPub$ and $\qPreKempeMeanSnd$. The search raises $q$ on every instance.
\item \emph{Bound.} With the layer-cake bound in place of the configuration LP, the mean $q$
is $\qLcMeanSyn$, $\qLcMeanPub$ and $\qLcMeanSnd$.
\item \emph{Front generators.} The matching peels alone give a mean $q$ of $\qPeelsMeanSyn$,
$\qPeelsMeanPub$ and $\qPeelsMeanSnd$.
\end{itemize}

\begin{table}[!t]\centering\scriptsize
\setlength{\tabcolsep}{1.2pt}
\begin{tabular}{lrrrrrr}
\toprule
corpus & LP & proof LP & rounds & match. & Kempe ($10^6$) & LP to 99.9\% \\
\midrule
synthetic & 47.5 & 21.5 & 156 & 2975 & 137 & 12.9 \\
public & 101.3 & 75.3 & 119 & 6545 & 160 & 12.8 \\
SNDlib & 56.2 & 32.7 & 22 & 1564 & 1 & 12.3 \\
\bottomrule
\end{tabular}

\caption{Work per instance (means). LP: all LP solves. Proof LP: the LP solves that certify
individual Pareto points (their duals also enter the bound). Rounds: odd-set separation
rounds. Match.: maximum-weight matching computations. Kempe: component evaluations. LP to
99.9\%: LP solves after which the certified $\HV_{\mathrm{hi}}$ is within $0.1\%$ of its final
value.}
\label{tab:work}
\end{table}

\paragraph{Work.} The bound converges within a few LP solves: after a mean of
$\lpToNineNineSyn$, $\lpToNineNinePub$ and $\lpToNineNineSnd$ solves, $\HV_{\mathrm{hi}}$ is
within $0.1\%$ of its final value (Table~\ref{tab:work}). The Kempe search empties its queue on
$\nKempeEmptyAll$ of the $\NInst$ instances and stops at its budget on the others.

\subsection{SNDlib Networks and Exact Fronts}\label{sec:snd}
The SNDlib networks bring the method back to its application. Under the node-exclusive model,
a conflict-free activation schedule is exactly a proper edge
coloring~\cite{hajek}. We use all $\nSnd$ SNDlib networks~\cite{sndlib}
($m$ from $\mMinSnd$ to $\mMaxSnd$). The weight $w_1$ is the traffic that a link carries when
the published demand matrix is routed along shortest paths with respect to link length, and
the weight $w_2$ is the great-circle length of the link. We scale each weight to integers with
maximum 200. Before branching, the certified $\varepsilon$ averages $\epsMeanSnd\%$ and $q$
averages $\qMeanSnd$.

The proof-carrying branch and bound then runs on every network (Table~\ref{tab:snd}) and
proves the front exact within the reference box on all $\nBnb$ networks, so $q=1$ after
branching. It proves $\nStepsBnb$ steps, visits $\nodesBnb$ nodes in total and adds
$\nNewPtsBnb$ new front points, of which the Kempe searches started at new points find
$\nNewPtsKempeBnb$. On $\nGlobalExact$ networks, the certified bounds $L_1$ and $L_2$ extend
this proof to the whole front.

An independent exact method computed the front of $\nCpsatAgree$ of the networks,
including the other $\nGlobalOther$: a lexicographic $\varepsilon$-constraint walk with the
CP-SAT solver of OR-Tools~\cite{cpsat}. On each of them, the two exact fronts are identical
point for point, so every SNDlib front is the exact front.

\begin{table}[!t]\centering\footnotesize
\setlength{\tabcolsep}{2.2pt}
\begin{tabular}{lrrrrr}
\toprule
network & $m$ & $|F|$ & $q$ & $|F^\ast|$ & nodes \\
\midrule
abilene & 15 & 5 & 0.9220 & 6 & 91 \\
polska & 18 & 9 & 0.9674 & 13 & 237 \\
nobel-us & 21 & 16 & 0.9779 & 16 & 301 \\
atlanta & 22 & 8 & 0.9483 & 11 & 318 \\
nobel-germany & 26 & 21 & 0.9765 & 27 & 1079 \\
pdh & 34 & 148 & 0.9930 & 185 & 27\,608 \\
geant & 36 & 148 & 0.9934 & 154 & 11\,731 \\
nobel-eu & 41 & 24 & 0.9876 & 33 & 1351 \\
di-yuan & 42 & 169 & 0.9907 & 261 & 106\,809 \\
janos-us & 42 & 40 & 0.9802 & 40 & 2610 \\
dfn-bwin & 45 & 211 & 0.9951 & 331 & 91\,293 \\
france & 45 & 161 & 0.9962 & 166 & 19\,350 \\
dfn-gwin & 47 & 219 & 0.9966 & 271 & 39\,864 \\
newyork & 49 & 365 & 0.9938 & 369 & 64\,532 \\
norway & 51 & 66 & 0.9852 & 83 & 12\,734 \\
sun & 51 & 97 & 0.9875 & 141 & 13\,826 \\
ta1 & 51 & 234 & 0.9953 & 247 & 27\,944 \\
cost266 & 57 & 82 & 0.9916 & 85 & 5469 \\
janos-us-ca & 61 & 74 & 0.9933 & 79 & 4626 \\
india35 & 80 & 367 & 0.9902 & 442 & 176\,987 \\
zib54 & 80 & 1117 & 0.9982 & 1154 & 110\,236 \\
giul39 & 86 & 692 & 0.9938 & 735 & 173\,075 \\
germany50 & 88 & 193 & 0.9941 & 229 & 26\,685 \\
pioro40 & 89 & 156 & 0.9885 & 209 & 47\,543 \\
ta2 & 108 & 741 & 0.9984 & 765 & 91\,244 \\
brain & 166 & 3168 & 0.9999 & 3168 & 8859 \\
\bottomrule
\end{tabular}

\caption{SNDlib networks: the returned front $F$ and its certified $q$ before branching, the
exact front $F^\ast$ after branching, and the branch-and-bound nodes.}
\label{tab:snd}
\end{table}

\paragraph{Calibration.} With the exact fronts in hand, we can check the certificate against
the truth. The inequalities $\HV_{\mathrm{lo}}\le\HV(F^\ast)\le\HV_{\mathrm{hi}}$ hold on every
network with an exact front, and every LP-proven point there lies on the exact front
($\nProvenCheckedExact$ points). At $r=1.1\cdot\mathrm{nadir}(F)$, $q$ factorizes as
$q=\eta_{\mathrm{front}}\cdot\eta_{\mathrm{bound}}$ with
$\eta_{\mathrm{front}}=\HV_{\mathrm{lo}}/\HV(F^\ast)$ and
$\eta_{\mathrm{bound}}=\HV(F^\ast)/\HV_{\mathrm{hi}}$. Before branching, on the $\nCalib$
networks with an exact front, the returned front captures on average $\etaFrontMean$ of the
true hypervolume (minimum $\etaFrontMin$), and the true hypervolume is on average
$\etaBoundMean$ of $\HV_{\mathrm{hi}}$ (minimum $\etaBoundMin$).

The exact split of Section~\ref{sec:gap}, applied to the $\nAttr$ networks, assigns on average
$\shareFront$ of the gap to the front, $\shareNonConvex$ to non-convexity and $\shareRelax$ to
the relaxation. The mean $\eta_{\mathrm{bound}}$ compares with $\etaConvexLimit$ for the
convex envelope (Proposition~\ref{prop:conv}), which is the best that any relaxation used
through $\varepsilon$-rows or weighted sums can reach. On $\nAtConvexLimit$ networks, the two
values agree to within $10^{-3}$. The non-convex share of the gap is lower on larger networks
(Spearman $\rho=\spearmanNonConvex$ against $m$, $p=\spearmanNonConvexP$), in agreement with
the disjoint-union experiment of Figure~\ref{fig:gap}(b).

\begin{figure*}[t]\centering
\includegraphics[width=\textwidth]{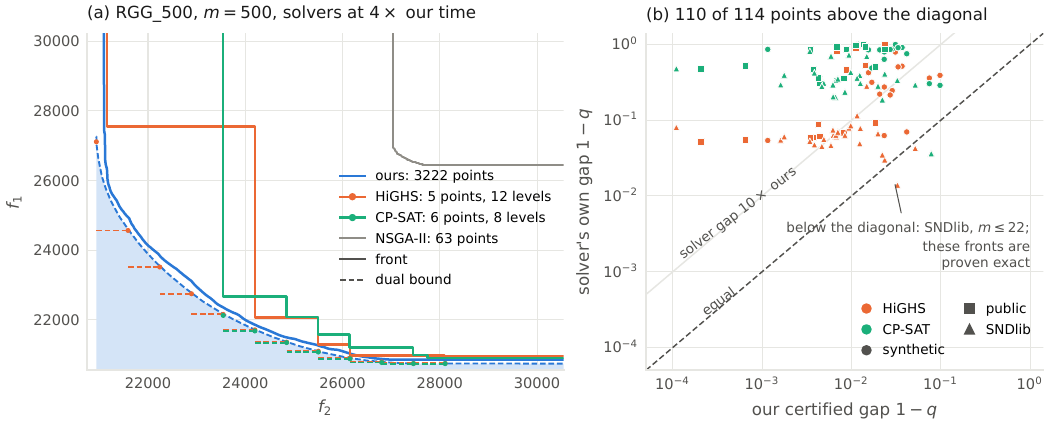}
\caption{\textbf{(a)} The synthetic RGG\_500 in objective space, with every baseline at
$4\times$ our running time: our front and our certified bound (shaded: no proper coloring lies
there), the fronts of the $\varepsilon$-constraint method with HiGHS and with CP-SAT, the
NSGA-II archive, and the dual bounds of the two solvers at the levels that they finished
within the limit. \textbf{(b)} Our certified gap $1-q$ against the gap that each solver proves
for its own front with its own dual bounds, with one point per instance and solver at
$4\times$. Of the $\nBaseFigRuns$ points, $\nBaseFigAbove$ lie above the diagonal. The points
below it belong to $\nBaseAboveSnd$ SNDlib networks with at most $\baseAboveMaxMSnd$ edges,
whose fronts the branch and bound proves exact within the reference box.}
\label{fig:base}
\end{figure*}

\subsection{More Than Two Objectives}
The third SNDlib objective is the number of distinct demands routed over a link, scaled in the
same way. Over the $\nSndThree$ networks, $q$ averages $\qMeanSndThree$
($\qNormMeanSndThree$ at the normalized point, minimum $q$ $\qMinSndThree$), and the LP proves
$\nProvenPtsSndThree$ tri-objective points Pareto-optimal (Table~\ref{tab:pobj}).

On the synthetic RGG\_250, we use $p$ independent weight vectors drawn uniformly from
$\{1,\dots,20\}$. At $p=3$, $q$ is $\qRggThree$ with $\lpRggThree$ LP solves and a front of
$\nFrontRggThree$ points. At $p=4$, $q$ is $\qRggFour$ with $\lpRggFour$ LP solves and
$\nFrontRggFour$ points. Every cell has an LP bound or an emptiness proof.

\begin{table}[!t]\centering\footnotesize
\setlength{\tabcolsep}{2.6pt}
\begin{tabular}{lrrrrrr}
\toprule
instance & $p$ & $m$ & $|F|$ & LP solves & $q_{\mathrm{norm}}$ & $q$ \\
\midrule
RGG\_250 & 3 & 250 & 1921 & 884 & 0.8972 & \textbf{0.9304} \\
RGG\_250 & 4 & 250 & 3753 & 2713 & 0.7673 & \textbf{0.8413} \\
\midrule
SNDlib, mean of 26 & 3 & & & 947 & 0.9271 & \textbf{0.9614} \\
\bottomrule
\end{tabular}

\caption{Certified quality for $p$ objectives at the normalized point ($q_{\mathrm{norm}}$)
and at $r=1.1\cdot\mathrm{nadir}(F)$ ($q$).}
\label{tab:pobj}
\end{table}

\subsection{Sensitivity to Weight Structure}
For each of the $\nSyn$ synthetic graphs, we draw weights from three families, with three seeds
each (Table~\ref{tab:fam}): independent uniform weights, positively correlated weights and
anti-correlated weights. The certified $\varepsilon$ averages $\famEpsUni\%$, $\famEpsCorr\%$
and $\famEpsAnti\%$, and it stays at or below $\famEpsMaxAll\%$ on all $\famNRuns$ runs.
Correlated weights give short fronts that lie close to the bound, and they give the smallest
$\varepsilon$.

\begin{table}[!t]\centering\footnotesize
\setlength{\tabcolsep}{3pt}
\begin{tabular}{lrrrr}
\toprule
weights & runs & mean $\varepsilon$ (\%) & max $\varepsilon$ (\%) & mean $q$ \\
\midrule
independent & 45 & 0.86 & 1.69 & 0.9665 \\
correlated & 45 & 0.57 & 1.49 & 0.9196 \\
anti-correlated & 45 & 1.05 & 1.92 & 0.9802 \\
\bottomrule
\end{tabular}

\caption{Three weight families on the $\nSyn$ synthetic graphs, three seeds each:
certified $\varepsilon$ and $q$ at $r=1.1\cdot\mathrm{nadir}(F)$.}
\label{tab:fam}
\end{table}

\subsection{Comparison with Baselines}
We compare with two exact approaches based on general-purpose solvers and with one heuristic.
The two exact approaches apply the $\varepsilon$-constraint method~\cite{haimes} to the
integer model with a binary variable per edge and slot, using HiGHS and CP-SAT~\cite{cpsat}
(one worker). Each solves the two unconstrained minima and then $12$ equally spaced levels of
$f_2$ over the $f_2$ range of our LP levels. Their bound set is the staircase of the solvers'
own dual bounds, and their front consists of the non-dominated incumbents.

The heuristic is the genetic algorithm NSGA-II~\cite{nsga2} (pymoo implementation, population
100, three seeds). It archives every proper coloring of every generation, and we score it by
the hypervolume of its front. Each baseline runs on one core with a wall-clock time limit of
$1\times$ and $4\times$ the running time of our method on the same instance. We measure that
running time on the same machine and cap it at $\baseCapMin$ minutes ($\nBaseCapped$ of the
$\NInst$ instances reach the cap). We score each baseline at our reference point
(Table~\ref{tab:base}, Figure~\ref{fig:base}).

\begin{table}[!t]\centering\footnotesize
\setlength{\tabcolsep}{2.2pt}
\begin{tabular}{llrrrr}
\toprule
method & corpus & \multicolumn{2}{c}{solver $q$} & \multicolumn{2}{c}{HV ratio} \\
\cmidrule(lr){3-4}\cmidrule(lr){5-6}
 & & $1\times$ & $4\times$ & $1\times$ & $4\times$ \\
\midrule
HiGHS $\varepsilon$-c. & synthetic & 0.240 & 0.637 & 7.25 & 1.42 \\
HiGHS $\varepsilon$-c. & public & 0.441 & 0.667 & 2.78 & 1.05 \\
HiGHS $\varepsilon$-c. & SNDlib & 0.860 & 0.932 & 1.07 & 1.04 \\
\midrule
CP-SAT $\varepsilon$-c. & synthetic & 0.070 & 0.243 & 3.24 & 1.11 \\
CP-SAT $\varepsilon$-c. & public & 0.157 & 0.372 & 2.26 & 1.06 \\
CP-SAT $\varepsilon$-c. & SNDlib & 0.462 & 0.624 & 1.07 & 1.04 \\
\midrule
NSGA-II & synthetic & -- & -- & $\infty$ & 16.73 \\
NSGA-II & public & -- & -- & 5.92 & 3.00 \\
NSGA-II & SNDlib & -- & -- & 1.22 & 1.11 \\
\bottomrule
\end{tabular}

\caption{Baselines at $1\times$ and $4\times$ the running time of our method per instance.
$\varepsilon$-c.: the $\varepsilon$-constraint method. Solver $q$: the solver's own front
against its own dual bounds (mean). HV ratio: hypervolume of our front over that of the
solver's front (median). A solver front with no point inside the reference box counts as
$\infty$. All values are at $r=1.1\cdot\mathrm{nadir}(F)$ of our front.}
\label{tab:base}
\end{table}

With the longer limit, the $\varepsilon$-constraint fronts come close to ours on the public
graphs and SNDlib. On every corpus, however, the mean solver $q$ stays below our mean $q$. Per
instance, it exceeds our $q$ before branching on $\nBaseAboveSnd$ of the $\nBaseInstSnd$
SNDlib networks, each with at most $\baseAboveMaxMSnd$ edges, and on these networks the branch
and bound (Section~\ref{sec:bnb}) proves our front exact within the reference box.

Against NSGA-II, the median hypervolume ratio favors our fronts on every corpus. The
hypervolume of each of the $\nBaseRunsAll$ baseline fronts is at most our certified
$\HV_{\mathrm{hi}}$, as it must be: the certificate does not depend on the front that it
judges.

\subsection{Large-Scale Instances}\label{sec:scale}
\begin{figure}[t]\centering
\includegraphics[width=\columnwidth]{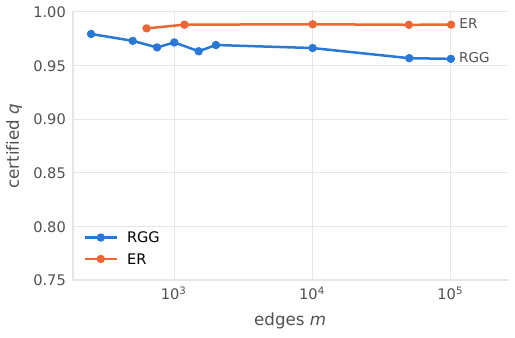}
\caption{Certified $q$ against the number of edges on random geometric (RGG) and
Erd\H{o}s--R\'enyi (ER) graphs, from the corpus instances to $m\approx10^5$.}
\label{fig:scale}
\end{figure}

We certify random geometric (RGG) and Erd\H{o}s--R\'enyi (ER) graphs with about $10^4$,
$5\cdot10^4$ and $10^5$ edges (Table~\ref{tab:scale}, Figure~\ref{fig:scale}), with integer
weights drawn uniformly from $\{1,\dots,20\}$. The peels, the LP levels and the shards of the
Kempe search run as independent parallel jobs. At $m\approx10^4$, the bound combines the
configuration LP with separation, the weighted-sum lines of Section~\ref{sec:gpu} and the
layer-cake lines; for larger $m$, it combines the weighted-sum lines with the layer-cake lines.

\scaleLpStartText{} Each line carries a certificate. The checker recomputes $q$ from the
configuration-LP and weighted-sum records alone, and its values agree with the reported values
to four decimals. From $m\approx10^4$ to $10^5$, $q$ is $\qRggTenK$, $\qRggFiftyK$ and
$\qRggHundredK$ on RGG and $\qErTenK$, $\qErFiftyK$ and $\qErHundredK$ on ER. The certified
$\varepsilon$ stays at or below $\epsMaxScale\%$.

\begin{table}[!t]\centering\scriptsize
\setlength{\tabcolsep}{2.0pt}
\begin{tabular}{lrrrrrrr}
\toprule
instance & $m$ & $k$ & $|F|$ & bound & $\varepsilon$ (\%) & $q_{\mathrm{norm}}$ & $q$ \\
\midrule
RGG\_10000 & 10\,000 & 19 & 1588 & cfg+gpu+lc & 0.79 & 0.9519 & \textbf{0.9662} \\
RGG\_50000 & 50\,000 & 23 & 1560 & gpu+lc & 0.87 & 0.9391 & \textbf{0.9568} \\
RGG\_100000 & 100\,000 & 21 & 1511 & gpu+lc & 0.88 & 0.9382 & \textbf{0.9562} \\
\midrule
ER\_10000 & 10\,016 & 29 & 1830 & cfg+gpu+lc & 0.31 & 0.9839 & \textbf{0.9884} \\
ER\_50000 & 49\,679 & 30 & 1825 & gpu+lc & 0.39 & 0.9834 & \textbf{0.9879} \\
ER\_100000 & 100\,414 & 31 & 2227 & gpu+lc & 0.42 & 0.9834 & \textbf{0.9880} \\
\bottomrule
\end{tabular}

\caption{Certified quality at scale. Bound cfg+gpu+lc: the configuration LP with odd-set
separation, GPU weighted-sum lines and layer-cake lines. Bound gpu+lc: GPU weighted-sum lines
and layer-cake lines.}
\label{tab:scale}
\end{table}

\section{Discussion}\label{sec:disc}
\paragraph{Cost.} The LP has $mk$ variables, and each level is an independent solve, so the
levels run in parallel. Proposition~\ref{prop:sf} and the SNDlib results suggest that the
branch and bound matters mainly on small instances, where it is cheap. At scale, the
first-order solver gives the bound from the cover and vertex-slot rows. At $m\approx10^4$, the
HiGHS lines with odd-set rows add $\cpuLineGainRgg$ (RGG) and $\cpuLineGainEr$ (ER) to $q$
over the other lines.

\paragraph{Extensions.} Every step stays valid under any additional constraint that only
removes colorings, such as forbidden slots for an edge or extra conflicts between edges: the
bound remains a relaxation, and we check every returned coloring against the constraint. Slots
of unequal length change the cost of a slot and need the same construction with a reweighted
objective in~\eqref{eq:lp}.

\section{Conclusion}\label{sec:concl}
Approximate Pareto fronts for scheduling problems are usually judged against one another. For
multi-objective sum edge coloring, this paper judges them against the true front instead, with
a proof that an independent program checks. One LP carries this proof. Each of its duals
bounds the front at every trade-off level, its roundings and a Kempe-chain search build the
front, and a proof-carrying branch and bound closes the non-convex pockets that scalarized
relaxations cannot reach.

The certified $\varepsilon$ averages $\epsMeanSyn\%$, $\epsMeanPub\%$ and $\epsMeanSnd\%$ on
the synthetic, public and SNDlib instances (SNDlib before branching). The branch and bound
proves every SNDlib front exact within the reference box, and together with an independent
exact method it shows that the front is exact on all $\nBnb$ networks. On the six scale
instances with $10^4$ to $10^5$ edges, the certificate gives $q\ge\qMinScale$ and
$\varepsilon\le\epsMaxScale\%$.

\paragraph{Reproducibility.} A program generates every number in this paper from persisted
artifacts, and the certificate pipeline is deterministic. The Kempe search stops after a fixed
number of component evaluations, not after a time, and a fixed rule breaks ties between equally
heavy matchings (one of the $\famNRuns$ weight-variant runs used a second fixed rule, recorded
in its artifact). A second run of the corpus reproduces every artifact.

The trees of the parallel branch and bound depend on the order in which its workers finish,
and the checker checks each tree. Each certificate stores its reference points, its bound
records, its front and a witness coloring for every front point, and the checker and the
verifier recompute $\varepsilon$ and $q$ from these files alone.

\FloatBarrier

\end{document}